\documentclass[14pt]{article}
\usepackage[margin=1in]{geometry}
\usepackage{amsmath,amssymb,amsthm,amsfonts}
\usepackage{enumitem}
\usepackage{lineno}
\usepackage{hyperref}
\usepackage{graphicx}
\hypersetup{
    colorlinks=true,
    citecolor=blue,
    linkcolor=blue,
    filecolor=blue,
    urlcolor=blue,
    pdftitle={Counterexample to Kahn's basis conjecture},
    pdfauthor={Nicholas Harvey}
}
\usepackage{cleveref}
\usepackage{caption2}
\usepackage{zref-clever}
\zcsetup{cap=true}
    \newtheorem{theorem}{Theorem}
    
    \newtheorem{claim}[theorem]{Claim}

    \newtheorem{conj}[theorem]{Conjecture}

\newcommand{\set}[1]{\left \{ #1 \right \}}                     
\newcommand{\bF}{\mathbb{F}}

\newcommand{\ClaimName}[1]{\label{clm:#1}}
\newcommand{\Conjecture}[1]{Conjecture~\ref{conj:#1}}
\newcommand{\ConjectureName}[1]{\label{conj:#1}}
\newcommand{\EquationName}[1]{\label{eq:#1}}
\newcommand{\Figure}[1]{Figure~\ref{fig:#1}}
\newcommand{\FigureName}[1]{\label{fig:#1}}

\begin{document}

\title{A counterexample to Kahn's conjecture on matroid bases}
\author{Nicholas J. A. Harvey}
\date\today
\maketitle

\begin{abstract}
In 1991, Kahn proposed a conjecture that generalizes
both Rota's basis conjecture and Dinitz's conjecture.
We give a counterexample to Kahn's conjecture for every even $n \geq 4$,
using only four distinct bases of a graphic matroid.
\end{abstract}
\section{Introduction}

For fifteen years, Dinitz's conjecture on partial Latin squares
stood as one of the most tantalizing questions in combinatorics.
Originally posed in 1979 \cite[p.~157]{erdos},
it was solved by a very elegant proof of Galvin \cite{galvin1995list},
as a special case of his result on list-edge coloring of bipartite graphs.
Letting $[n] = \set{1,\ldots,n}$, we state the conjecture as follows.

\begin{conj}[Dinitz '79]
Let $n$ be a positive integer.
For each $i,j \in [n]$, let $L_{i,j}$ be a set of size $n$.
Then we may select an array $a_{i,j}$ of values, $i,j \in [n]$,
where each $a_{i,j} \in L_{i,j}$,
such that no element appears twice in any row or column.
\end{conj}

In 1989, Rota made another famous conjecture about matroid bases \cite[p.~226]{huang}.
It remains unsolved, although it is known to be true in certain cases;
see, e.g., \cite{chan,drisko,geelen,glynn,wild}.

\begin{conj}[Rota '89]
Let $n$ be a positive integer, and consider any matroid of rank $n$.
For each $i,j \in [n]$, let $b_{i,j}$ be an element of that matroid, where these are not necessarily distinct.
Suppose that each row forms a basis.
Then we may permute the elements in each row such that every column becomes a basis too.
\end{conj}

In 1991, Kahn made an intriguing conjecture that generalizes the previous two~\cite[p.~227]{huang}
\cite[p.~5]{kahn}.

\begin{conj}[Kahn '91]
\ConjectureName{kahn}
Let $n$ be a positive integer, and consider any matroid of rank $n$.
For each $i,j \in [n]$, let $B_{i,j}$ be a basis.
Then we may select an array $a_{i,j}$ of elements, $i,j \in [n]$,
where each $a_{i,j} \in B_{i,j}$,
such that each row and each column form a basis.
\end{conj}

Dinitz's conjecture is the special case in which the matroid is the uniform matroid of rank $n$,
i.e., any $n$ distinct elements form a basis.
Rota's conjecture is the special case in which, for every row,
all bases in that row are identical.
Some positive progress towards \Conjecture{kahn} was presented by
Buci{\'{c}} et al.~\cite{bucic}, who prove an approximate version of it.
Nevertheless, we show that the full conjecture is false.
Kahn also proposed what he called ``one very (may be too) general'' conjecture
\cite[p.~5, Conjecture 1.8]{kahn}.
Taking $G=K_{n,n}$, and replacing duplicated elements in the input bases with parallel copies,
shows that our counterexample refutes this conjecture too.

\begin{theorem}
Kahn's conjecture is false for every even $n \geq 4$.
The examples use graphic matroids, so they are valid over every field.
\end{theorem}

The conjecture is also false for every odd $n \geq 5$,
again using four different bases of graphic matroids.
This manuscript omits the proofs for odd $n$.
For $n=5$, we use an ad hoc construction involving four spanning trees of $K_6$.
For odd $n\geq 7$, the construction of Section~\ref{sec:even} can be modified
by attaching a pendant edge (a coloop) to a wheel with \(n-1\) spokes,
then assigning odd spokes to the first two columns instead of just the first.
Our Lean formalization \cite{Lean} uses Mathlib
to verify the counterexamples over every field for all \(n\geq 4\).

\subsection{Methodology}

Throughout the fall of 2026 I experimented with using AI tools (ChatGPT and Claude) to explore
connections between results in graph coloring, such as Galvin's theorem,
and matroidal questions, such as Rota's conjecture.
Although these explorations produced a huge number of partial results on small instances,
no comprehensive theory emerged.
Eventually these explorations led to ``DP-coloring'' (or ``correspondence coloring'') 
\cite{dvorak},
and in particular to the lower bound by Bernshteyn and Kostochka \cite{Bernsheyn}.
This provided the insight that subtle parity issues can arise
in these sorts of coloring questions.
On December 3, 2026, the AI tools were provided with
Bernshteyn and Kostochka's work as a suggestion for designing counterexamples.
They were also given a proof of Rota's conjecture for $n=4$ to suggest
how to exploit the freedom of Kahn's conjecture to vary the input bases.
These suggestions led to the counterexamples described in this paper.
I wrote this manuscript and drew its figures.

\section{A complete proof for $n=4$}

In this section we give the argument for the case $n=4$.
The matroid is the graphic matroid of a $5$-vertex wheel graph,
which has $8$ elements and rank $4$.
Its elements can be visualized as the four ``spoke'' edges and four ``rim'' edges in a wheel,
as shown in the following diagram.

\begin{figure}[h]
\begin{center}
\includegraphics[width=3.5cm,trim=0cm 4.2in 10.04in 0cm,clip,page=10]{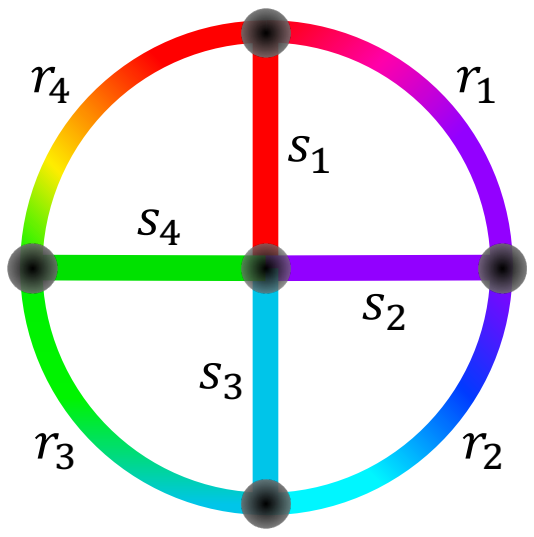}
\end{center}
\caption{A wheel graph with five vertices}
\FigureName{wheel}
\end{figure}

\newcommand{\SONE}{\includegraphics[width=1em,trim=0cm 4.2in 10.04in 0cm,clip,page=1]{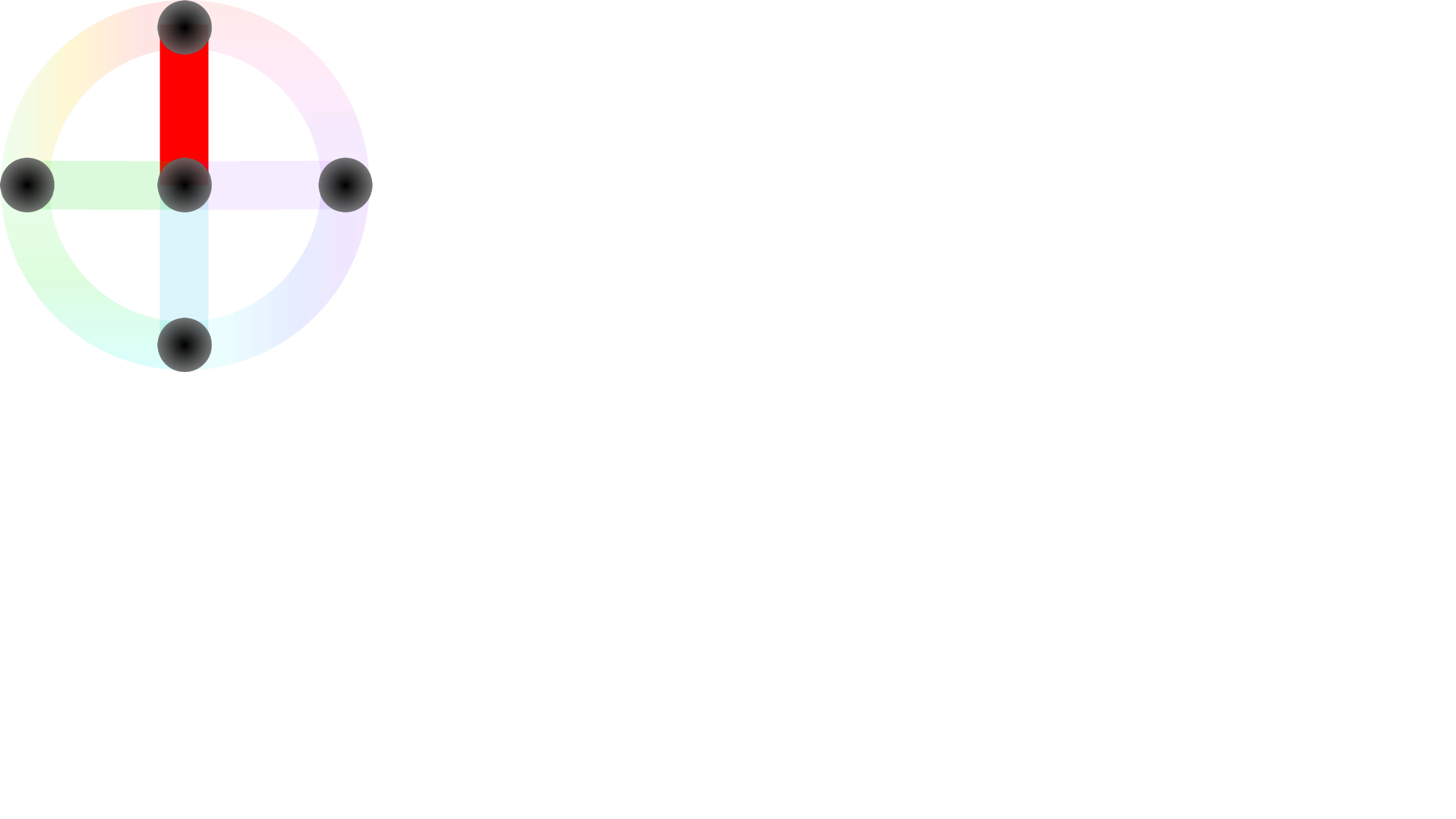}}
\newcommand{\STWO}{\includegraphics[width=1em,trim=0cm 4.2in 10.04in 0cm,clip,page=2]{Figures2.pdf}}
\newcommand{\STHREE}{\includegraphics[width=1em,trim=0cm 4.2in 10.04in 0cm,clip,page=3]{Figures2.pdf}}
\newcommand{\SFOUR}{\includegraphics[width=1em,trim=0cm 4.2in 10.04in 0cm,clip,page=4]{Figures2.pdf}}
\newcommand{\RONE}{\includegraphics[width=1em,trim=0cm 4.2in 10.04in 0cm,clip,page=5]{Figures2.pdf}}
\newcommand{\RTWO}{\includegraphics[width=1em,trim=0cm 4.2in 10.04in 0cm,clip,page=6]{Figures2.pdf}}
\newcommand{\RTHREE}{\includegraphics[width=1em,trim=0cm 4.2in 10.04in 0cm,clip,page=7]{Figures2.pdf}}
\newcommand{\RFOUR}{\includegraphics[width=1em,trim=0cm 4.2in 10.04in 0cm,clip,page=8]{Figures2.pdf}}
\newcommand{\RONERTHREE}{\includegraphics[width=1em,trim=0cm 4.2in 10.04in 0cm,clip,page=12]{Figures2.pdf}}
\newcommand{\SONESTWORONE}{\includegraphics[width=1em,trim=0cm 4.2in 10.04in 0cm,clip,page=13]{Figures2.pdf}}
\newcommand{\SONESTWO}{\includegraphics[width=1em,trim=0cm 4.2in 10.04in 0cm,clip,page=14]{Figures2.pdf}}
\newcommand{\STHREESFOURRTHREE}{\includegraphics[width=1em,trim=0cm 4.2in 10.04in 0cm,clip,page=15]{Figures2.pdf}}
\newcommand{\STHREESFOUR}{\includegraphics[width=1em,trim=0cm 4.2in 10.04in 0cm,clip,page=16]{Figures2.pdf}}
\newcommand{\RTWORFOUR}{\includegraphics[width=1em,trim=0cm 4.2in 10.04in 0cm,clip,page=17]{Figures2.pdf}}
\newcommand{\STWOSTHREE}{\includegraphics[width=1em,trim=0cm 4.2in 10.04in 0cm,clip,page=18]{Figures2.pdf}}
\newcommand{\SFOURSONE}{\includegraphics[width=1em,trim=0cm 4.2in 10.04in 0cm,clip,page=19]{Figures2.pdf}}
\newcommand{\SONESTHREE}{\includegraphics[width=1em,trim=0cm 4.2in 10.04in 0cm,clip,page=20]{Figures2.pdf}}
\newcommand{\STWOSFOUR}{\includegraphics[width=1em,trim=0cm 4.2in 10.04in 0cm,clip,page=21]{Figures2.pdf}}
\newcommand{\RONERTWO}{\includegraphics[width=1em,trim=0cm 4.2in 10.04in 0cm,clip,page=22]{Figures2.pdf}}
\newcommand{\RTHREERFOUR}{\includegraphics[width=1em,trim=0cm 4.2in 10.04in 0cm,clip,page=23]{Figures2.pdf}}
\newcommand{\RFOURRONE}{\includegraphics[width=1em,trim=0cm 4.2in 10.04in 0cm,clip,page=24]{Figures2.pdf}}
\newcommand{\RTWORTHREE}{\includegraphics[width=1em,trim=0cm 4.2in 10.04in 0cm,clip,page=25]{Figures2.pdf}}
\newcommand{\SONESTHREERONERTHREE}{\includegraphics[width=1em,trim=0cm 4.2in 10.04in 0cm,clip,page=26]{Figures2.pdf}}

More formally, fix any field $\bF$.
Let $s_1,\ldots,s_4$ be the standard basis of $\bF^4$,
and define $r_i = s_{i+1} - s_i$, where the indices are taken modulo $4$.
These vectors give a representation over $\bF$ of the graphic matroid
for this wheel graph.
To aid the reader, we will use images to denote the edges of the graph,
e.g., \SONE\ denotes $s_1$ and \RTWO\ denotes $r_2$.
Furthermore, an image with multiple edges denotes the corresponding set,
e.g., \RONERTHREE\ denotes the set of edges $\set{r_1,r_3}$.

The counterexample for $n=4$ uses the bases $B_{i,j}$, for $i,j \in [4]$,
as shown in \Figure{KahnBases}.
The construction may be summarized as follows.
\begin{itemize}
\item Bases in column $1$ receive odd spokes; bases in other columns receive even spokes.

\item Bases in row $1$ receive odd rims; bases in other rows receive even rims.
\end{itemize}
In each cell of \Figure{KahnBases}, the four chosen edges form a path through all
five vertices, and hence they form a spanning tree.

\begin{figure}[t]
\centering
\includegraphics[width=0.7\textwidth,trim=0cm 0.45in 3.5in 0cm,clip,page=11]{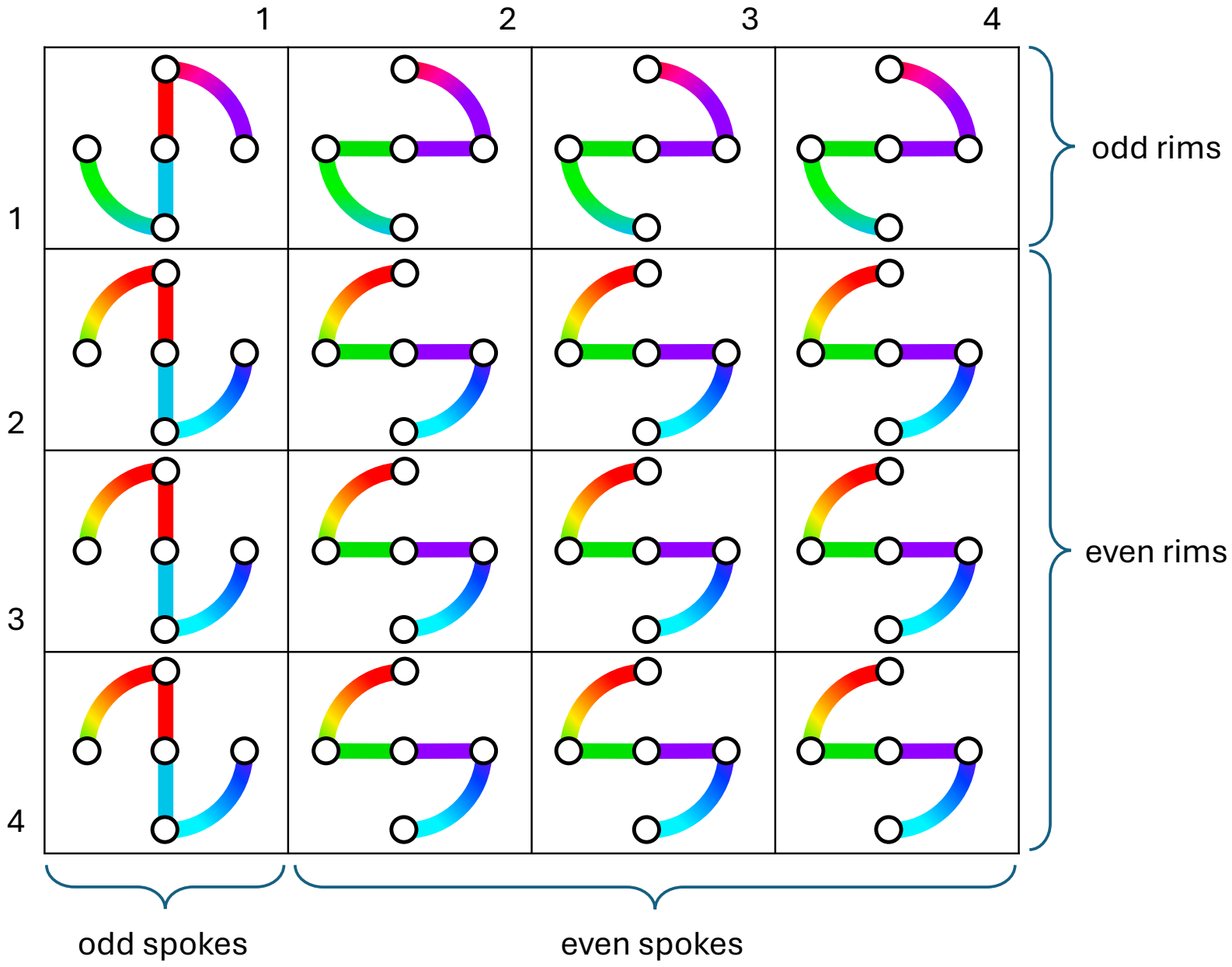}
\caption{The definition of the bases $B_{i,j}$.}
\FigureName{KahnBases}
\end{figure}

\begin{theorem}
This example has no selection satisfying the conditions of \Conjecture{kahn}.
\end{theorem}
\begin{proof}
We suppose for the sake of contradiction that such a selection existed.

Each row can pick at most two rims because it has only two distinct rims.
Similarly, each column can pick at most two spokes, because it has only two distinct spokes.
In total at most $8$ rims are chosen (by adding over all rows)
and at most $8$ spokes are chosen (by adding over all columns).
Those bounds must all hold with equality since a selection must choose $16$ vectors in total.
We conclude that:
\begin{equation}
\EquationName{exactlytwo}
\text{exactly two spokes and exactly two rims are chosen from each row and each column.}
\end{equation}

\begin{claim}
\ClaimName{oddspokes}
The first row picks neither odd spoke, i.e., neither of \SONESTHREE.
\end{claim}
\begin{proof}
By \eqref{eq:exactlytwo}, row $1$ must choose both of its rim edges, which are \RONERTHREE.
This affects which spokes it can choose. 
Since \SONESTWORONE\ form a cycle, it cannot choose both of \SONESTWO.
Similarly, since \STHREESFOURRTHREE\ form a cycle, it cannot choose both of \STHREESFOUR.
Since it must choose exactly two spokes, 
\begin{equation}
\EquationName{row1choice}
\text{row $1$ must choose exactly one of \SONESTWO, and exactly one of \STHREESFOUR.}
\end{equation}

\noindent By a similar argument, rows $2,3,4$ must each choose both their rim edges, which are \RTWORFOUR.
Thus, to avoid a cycle,
\begin{equation}
\EquationName{rowOtherchoice}
\text{rows $2,3,4$ must each choose exactly one of \STWOSTHREE, and exactly one of \SFOURSONE.}
\end{equation}

Next we observe that, in total, there are exactly four selections from \STWOSTHREE,
and exactly four selections from \SFOURSONE.
This is due to condition \eqref{eq:exactlytwo}: column $1$ must pick \SONESTHREE\ once each,
whereas every other column must pick \STWOSFOUR\ once each.
However, by \eqref{eq:rowOtherchoice}, rows $2,3,4$ in total contribute three selections from \STWOSTHREE\ and three selections from \SFOURSONE.
Thus, in order to obtain the required four selections,
row $1$ must supply exactly one selection from \STWOSTHREE\ and exactly one from \SFOURSONE.

Row $1$'s spoke choices are now quite constrained.
Combining the previous observation with \eqref{eq:row1choice}, we see that row $1$ selects
\[
\text{
 exactly one of \SONESTWO,
 exactly one of \STWOSTHREE,
 exactly one of \STHREESFOUR,
 and exactly one of \SFOURSONE.}
\]
In other words, row $1$ cannot pick consecutive spokes:
it must either pick both of \STWOSFOUR, or pick both of \SONESTHREE.
But within row $1$, \SONESTHREE\ appear only in $B_{1,1}$, so at most one of them can be chosen.
Thus, the two spokes chosen from row $1$ must be \STWOSFOUR.
\end{proof}

The next claim is similar to the previous one.

\begin{claim}
\ClaimName{oddrims}
The first column picks neither odd rim, i.e., neither of \RONERTHREE.
\end{claim}
\begin{proof}
Recall from \eqref{eq:exactlytwo} that column $1$ selects both of \SONESTHREE.
The left and right outer vertices each need at least one of their incident
rim edges selected. 
Since column $1$ selects exactly two rim edges, by \eqref{eq:exactlytwo} again,
we see that
\begin{equation}
\EquationName{col1choice}
\text{column $1$ must select exactly one of \RONERTWO, and exactly one of \RTHREERFOUR.}
\end{equation}
\noindent
Similarly, columns $2,3,4$ each select both of \STWOSFOUR\ and each select exactly two rims.
To obtain a spanning tree, we see that
\begin{equation}
\EquationName{colOtherchoice}
\text{columns $2,3,4$ must each select exactly one of \RFOURRONE, and exactly one of \RTWORTHREE.}
\end{equation}

Next we observe that, in total, there are exactly four selections from \RFOURRONE,
and exactly four selections from \RTWORTHREE.
This is due to condition \eqref{eq:exactlytwo}: row $1$ must pick \RONERTHREE\ once each,
whereas every other row must pick \RTWORFOUR\ once each.
However, by \eqref{eq:colOtherchoice}, columns $2,3,4$ in total contribute
three selections from \RFOURRONE, and three selections from \RTWORTHREE.
Thus, in order to obtain the required four selections,
column $1$ must supply exactly one selection from \RFOURRONE, and exactly one selection from
\RTWORTHREE.

Column $1$'s rim choices are now quite constrained.
Combining the previous observation with \eqref{eq:col1choice}, we see that column $1$ selects
\[
\text{
 exactly one of \RONERTWO,
 exactly one of \RTWORTHREE,
 exactly one of \RTHREERFOUR,
 and exactly one of \RFOURRONE.}
\]
In other words, column $1$ cannot pick consecutive rims:
it must either pick both of \RTWORFOUR, or pick both of \RONERTHREE.
But within column $1$, \RONERTHREE\ appear only in $B_{1,1}$, so at most one of them can be chosen.
Thus, the two rims chosen from column $1$ are \RTWORFOUR.
\end{proof}

Claims~\ref{clm:oddspokes} and~\ref{clm:oddrims} together
imply that the element $a_{1,1}$ selected from $B_{1,1}$ 
cannot be any of \SONESTHREERONERTHREE, which is precisely $B_{1,1}$.
This is a contradiction.
\end{proof}

\section{A proof for all even \texorpdfstring{$n \geq 4$}{n >= 4}}
\label{sec:even}

In this section we present a straightforward generalization of the proof for $n=4$
to the case of $n=2m$ where $m \geq 2$ is an integer.
The matroid is the graphic matroid of a wheel graph on $n+1$ vertices,
which has $2n$ edges and rank $n$.
Its elements can be visualized as the $n$ ``spoke'' edges and $n$ ``rim'' edges in a wheel,
as in \Figure{wheel}.

More formally, fix any field $\bF$.
Let $s_1,\ldots,s_n$ be the standard basis of $\bF^n$,
and define $r_i = s_{i+1} - s_i$, where the indices are taken modulo $n$.
These vectors give a representation over $\bF$ of the graphic matroid
for the wheel on $n+1$ vertices.

We define the following sets of edges.
\begin{equation*}
\begin{array}{llll}
\text{Odd Rims:}~&    OR ~=~ \set{r_1,r_3,\ldots,r_{n-1}} &\quad
\text{Odd Spokes:}~&  OS ~=~ \set{s_1,s_3,\ldots,s_{n-1}} \\
\text{Even Rims:}~&   ER ~=~ \set{r_2,r_4,\ldots,r_n} &\quad
\text{Even Spokes:}~& ES ~=~ \set{s_2,s_4,\ldots,s_n} 
\end{array}
\end{equation*}
For $i, j \in [n]$, define the set
\[
B_{i,j} ~=~ \underbrace{\begin{Bmatrix} OR &\text{(if $i=1$)} \\ ER &\text{(if $i>1$)}
\end{Bmatrix}}_{\text{rows determine rims}}
     ~\cup~ \underbrace{\begin{Bmatrix} OS &\text{(if $j=1$)} \\ ES &\text{(if $j>1$)}
     \end{Bmatrix}}_{\text{columns determine spokes}}.
\]
For each $B_{i,j}$, the rim edges form a perfect matching of the outer vertices. 
Exactly one endpoint of each matching edge is joined to the center vertex by a spoke in $B_{i,j}$.
Thus, each $B_{i,j}$ corresponds to a spanning tree, and hence is a basis of $\bF^n$.

\begin{theorem}
This example has no selection satisfying the conditions of \Conjecture{kahn}.
\end{theorem}
\begin{proof}
We suppose for the sake of contradiction that such a selection existed.

Each row can pick at most $m=n/2$ rims because it has only $m$ distinct rims.
Similarly, each column can pick at most $m$ spokes, because it has only $m$ distinct spokes.
In total at most $mn$ rims are chosen (by adding over all rows)
and at most $mn$ spokes are chosen (by adding over all columns).
Those bounds must all hold with equality since a selection must choose
exactly $2mn=n^2$ vectors in total.
We conclude that:
\begin{equation}
\EquationName{exactlym}
\text{exactly $m$ spokes and exactly $m$ rims are chosen from each row and each column.}
\end{equation}

\begin{claim}
\ClaimName{oddspokesN}
The first row picks nothing from $OS$.
\end{claim}
\begin{proof}
By \eqref{eq:exactlym}, row $1$ must choose all of its rims, which are the odd rims.
This affects which spokes it can choose without forming a cycle.
Since row $1$ must choose exactly $m$ spokes, 
\begin{equation}
\EquationName{row1choiceN}
\text{row $1$ must choose exactly one of $\set{s_{2i-1},s_{2i}}$ for $i \in [m]$.}
\end{equation}
\noindent By a similar argument, rows $2,\ldots,n$ must each choose all their rims,
which are the even rims. Thus, to avoid a cycle,
\begin{equation}
\EquationName{rowOtherchoiceN}
\text{rows $2,\ldots,n$ must each choose exactly one of $\set{s_{2i},s_{2i+1}}$ for $i \in [m]$.}
\end{equation}

Next we observe that, in total, there are exactly $n$ selections from 
$\set{s_{2i},s_{2i+1}}$ for each $i \in [m]$.
This is due to condition \eqref{eq:exactlym}: column $1$ must pick every element
of $OS$ exactly once, 
whereas every other column must pick every element of $ES$ exactly once.
However, by \eqref{eq:rowOtherchoiceN}, rows $2,\ldots,n$ in total contribute $n-1$ selections from
each $\set{s_{2i},s_{2i+1}}$.
Thus, in order to obtain the required $n$ selections,
row $1$ must supply exactly one selection from each $\set{s_{2i},s_{2i+1}}$.

Row $1$'s spoke choices are now quite constrained.
Combining the previous observation with \eqref{eq:row1choiceN}, we see that row $1$ selects
\[
\text{
 exactly one of $\set{s_{2i-1},s_{2i}}$
 and exactly one of $\set{s_{2i},s_{2i+1}}$
 for each $i \in [m]$.}
\]
In other words, row $1$ cannot pick consecutive spokes:
it must either pick all of $OS$ or $ES$.
But within row $1$, the elements of $OS$ appear only in $B_{1,1}$,
so at most one of them can be chosen.
Thus, row $1$ must choose exactly the spokes in $ES$.
\end{proof}

The next claim is similar to the previous one.

\begin{claim}
\ClaimName{oddrimsN}
The first column picks nothing from $OR$.
\end{claim}
\begin{proof}
By \eqref{eq:exactlym}, column $1$ must select all of its spokes, which are the odd spokes.
Each of the $m$ outer vertices without a selected spoke must therefore have one of its incident
rim edges selected. 
Since column $1$ selects exactly $m$ rim edges, by \eqref{eq:exactlym} again, we see that
\begin{equation}
\EquationName{col1choiceN}
\text{column $1$ must select exactly one of $\set{r_{2i-1},r_{2i}}$ for $i \in [m]$.}
\end{equation}
\noindent
Similarly, columns $2,\ldots,n$ each select all of their spokes (the even spokes)
and each select exactly $m$ rims.
To obtain a spanning tree, we see that
\begin{equation}
\EquationName{colOtherchoiceN}
\text{columns $2,\ldots,n$ must each select exactly one of $\set{r_{2i},r_{2i+1}}$ for $i \in [m]$.}
\end{equation}

Next we observe that, in total, there are exactly $n$ selections from 
$\set{r_{2i},r_{2i+1}}$ for each $i \in [m]$.
This is due to condition \eqref{eq:exactlym}: row $1$ must pick every element of $OR$
exactly once,
whereas every other row must pick every element of $ER$ exactly once.
However, by \eqref{eq:colOtherchoiceN}, columns $2,\ldots,n$ in total contribute $n-1$ selections
from each $\set{r_{2i},r_{2i+1}}$.
Thus, in order to obtain the required $n$ selections,
column $1$ must supply exactly one selection from each $\set{r_{2i},r_{2i+1}}$.

Column $1$'s rim choices are now quite constrained.
Combining the previous observation with \eqref{eq:col1choiceN}, we see that column $1$ selects
\[
\text{
 exactly one of $\set{r_{2i-1},r_{2i}}$
 and exactly one of $\set{r_{2i},r_{2i+1}}$
 for each $i \in [m]$.}
\]
In other words, column $1$ cannot pick consecutive rims:
it must either pick all of $OR$ or $ER$.
But within column $1$, the elements of $OR$ appear only in $B_{1,1}$,
so at most one of them can be chosen.
Thus, column $1$ must choose exactly the rims in $ER$.
\end{proof}

Claims~\ref{clm:oddspokesN} and~\ref{clm:oddrimsN} together
imply that the element $a_{1,1}$ selected from $B_{1,1}$ cannot belong to $OS \cup OR$.
However, $B_{1,1} = OS \cup OR$, so this is a contradiction.
\end{proof}

\section*{Acknowledgements}

I thank Bruce Shepherd for many helpful discussions and encouragement.
I am also grateful to David Avis and Ken-ichi Kawarabayashi for the opportunity to 
speak at the WOGGA conference in Kyoto, Japan.
The invitation to this event provided the impetus for this work.

\bibliographystyle{amsplain}
\providecommand{\bysame}{\leavevmode\hbox to3em{\hrulefill}\thinspace}
\providecommand{\MR}{\relax\ifhmode\unskip\space\fi MR }
\providecommand{\MRhref}[2]{%
  \href{http://www.ams.org/mathscinet-getitem?mr=#1}{#2}
}
\providecommand{\href}[2]{#2}

\end{document}